\documentclass[11pt,letterpaper]{article}
\usepackage{MathStyle}
\usepackage[compact]{PaperStyle} 

\newcommand{\Bd}{B^d}                           
\newcommand{\Sd}{S^{d-1}}                       

\title{Rado's Covering Problem and Kissing Numbers}
\author{Nicola Wengiel}
\affiliation{Department of Mathematics, FAU Erlangen-N\"urnberg}
\email{nicola.wengiel@fau.de}
\hypersetup{pdftitle={Rado's Covering Problem and Kissing Numbers},pdfauthor={Nicola Wengiel}}

\begin{document}
\maketitle
\begin{abstract}
Rado's covering problem for the Euclidean unit ball $B^d$ asks for the largest constant $f(B^d)$ such that every finite family of unit balls in $\mathbb{R}^d$ contains a pairwise disjoint subfamily whose union has volume at least $f(B^d)$ times the volume of the union of the family. We prove that $f(B^d)\ge\frac12\beta^{-d}$ for every $d$, where $\beta=3\sqrt3/2\approx2.598$. This is an exponential improvement over the recent bound of Dall'Ara and Dumitrescu, who proved $f(B^d)\ge2.910^{-d}$ for large $d$. In the other direction, families of unit balls centered at the origin and on a sphere of radius $2$ show that $3^df(B^d)$ is at most the kissing number $\tau_d$. Since $3/\beta=2/\sqrt3$, this means that the base $\beta$ cannot be lowered without an exponential improvement of the classical lower bound $\tau_d\ge(2/\sqrt3)^{d+o(d)}$ of Chabauty, Shannon and Wyner. Moreover, if this bound is tight, then $f(B^d)=\beta^{-d+o(d)}$.
\end{abstract}
\makepapercontents

\section{Introduction}
\label{sec:Introduction}

The finitary Vitali covering lemma asserts that every finite family $\calC$ of balls in $\R^d$ contains a pairwise disjoint subfamily $\calS$ with $\abs{\bigcup\calS}\ge3^{-d}\abs{\bigcup\calC}$, where $\abs{\cdot}$ denotes Lebesgue measure. The proof, which goes back to Vitali~\cite{Vitali08}, is greedy: select a largest ball, discard all balls that meet it, and repeat. Each discarded ball meets a selected ball of at least the same radius and is therefore contained in the concentric ball of three times that radius. In a letter to Sierpi\'nski, Tibor Rad\'o~\cite{Rado28} observed that the optimal constant for intervals is $1/2$ and asked for the optimal constant for axis-parallel squares of arbitrary sizes, which he believed to be $1/4$. Ajtai~\cite{Ajtai73} showed that it is smaller, but its value is still wide open: it is only known to lie between $0.1179$ and $0.2474$~\cite{BeregDumitrescuJiang10}.

Richard Rado~\cite{Rado49} introduced the following general setting. For a centrally symmetric convex body $K\subset\R^d$, let $F(K)$ and $f(K)$ denote the largest constants $\lambda$ such that every finite family $\calC$ of homothetic copies of $K$, respectively of translates of $K$, contains a pairwise disjoint subfamily $\calS$ with $\abs{\bigcup\calS}\ge\lambda\abs{\bigcup\calC}$. Then
\begin{equation}\label{eq:BasicBounds}
    3^{-d}\le F(K)\le f(K)\le2^{-d}.
\end{equation}
The lower bound follows from Vitali's argument, and the middle inequality holds because translates are homothetic copies. The upper bound follows from families of translates of $K$ that all contain the origin: any two of them intersect, and their unions can nearly fill a translate of $2K$. Determining or estimating $F(K)$ and $f(K)$ is known as Rado's covering problem; see the survey of Dall'Ara and Dumitrescu~\cite{DallAraDumitrescu26Survey} for its history.

For general $K$, Rado~\cite[Theorem~8]{Rado49} slightly improved the lower bound $3^{-d}$ for both $F(K)$ and $f(K)$, and Xie and Ge~\cite[Theorem~1.4]{XieGe26} proved $f(K)\ge2/(3^d+2^d)$. Moreover, $F(K)$ and $f(K)$ have the same exponential order, since $F(K)\ge(e^{-1}+o(1))\,f(K)/(d\log d)$ by a theorem of Dall'Ara~\cite[Theorem~2.2]{DallAra25}. For the cube $Q^d=[-1,1]^d$, Sokolin~\cite{Sokolin40} and Rado~\cite[Theorem~9]{Rado49} showed that the upper bound in \eqref{eq:BasicBounds} is attained, that is, $f(Q^d)=2^{-d}$ (see \cite[Section~4]{DallAraDumitrescu26Survey}). Hence $F(Q^d)\ge(e^{-1}+o(1))\,2^{-d}/(d\log d)$~\cite[Theorem~1.3]{DallAra25}.

In contrast, for the Euclidean unit ball $\Bd$, the exponential order of $f(\Bd)$ is unknown. Xie and Ge~\cite[Theorem~1.6]{XieGe26} improved the lower bound $3^{-d}$ by a factor of order $d$, and Dall'Ara and Dumitrescu~\cite[Theorems~1.1 and~1.3]{DallAraDumitrescu26Exp} improved both bounds in \eqref{eq:BasicBounds} for $f(\Bd)$ by exponential factors. For large $d$, they showed that
\begin{equation}\label{eq:DDBounds}
    2.910^{-d}\le f(\Bd)\le2.447^{-d}.
\end{equation}
Narrowing the gap in \eqref{eq:DDBounds} is the main open problem in~\cite[Section~7.2]{DallAraDumitrescu26Survey}.

\paragraph{Results.}
Our main result lowers the base $2.910$ in \eqref{eq:DDBounds} to $\beta\coloneqq3\sqrt3/2\approx2.598$.

\begin{theorem}
    \label{thm:LowerBound}
    For every $d\ge1$, we have $f(\Bd)\ge\frac12\beta^{-d}$.
\end{theorem}

This improves the lower bound in \eqref{eq:DDBounds} by an exponential factor, so that $\frac12\beta^{-d}\le f(\Bd)\le2.447^{-d}$ for large $d$. We are mainly interested in the exponential order and do not optimize for small $d$; for instance, the bound $2/(3^d+2^d)$ of Xie and Ge is larger than $\frac12\beta^{-d}$ for $d\le9$.

To explain the base $\beta$, we relate $f(\Bd)$ to the kissing number $\tau_d$, the largest number of unit balls with pairwise disjoint interiors that touch a fixed unit ball, or equivalently of points on the unit sphere $\Sd$ with pairwise distances at least $1$, that is, with pairwise angles at least $\pi/3$.

\begin{proposition}
    \label{prop:UpperBound}
    For every $d\ge1$, we have $3^df(\Bd)\le\tau_d$.
\end{proposition}

The proof uses families of unit balls centered at the origin and at finitely many points of the sphere of radius $2$ about the origin: their unions can nearly fill the ball of radius $3$, while pairwise disjoint balls among them correspond to kissing configurations. Dall'Ara and Dumitrescu~\cite[Section~5]{DallAraDumitrescu26Exp} derived the upper bound in \eqref{eq:DDBounds} from families of unit balls centered in a ball of radius $r$, using radial projection and the Kabatiansky--Levenshtein bound~\cite{KabatianskyLevenshtein78} for spherical codes with minimum angle $2\arcsin(1/r)$. For $r=2$, this is the kissing angle $\pi/3$, and their argument gives $3^df(\Bd)\le\tau_d+1$, which is essentially \cref{prop:UpperBound}. The new point is its combination with \cref{thm:LowerBound}.

The exponential order of $\tau_d$ is unknown. The classical lower bound of Chabauty~\cite{Chabauty53}, Shannon~\cite{Shannon59} and Wyner~\cite{Wyner65}, in the form stated in \cite{JenssenJoosPerkins18}, is
\begin{equation}\label{eq:CSW}
    \tau_d\ge(1+o(1))\sqrt{\frac{3\pi d}{8}}\,\Bigl(\frac{2}{\sqrt3}\Bigr)^d.
\end{equation}
Jenssen, Joos and Perkins~\cite{JenssenJoosPerkins18} improved it by a factor of order $d$, and Gil Fern\'andez, Kim, Liu and Pikhurko~\cite{GilFernandezKimLiuPikhurko25} by a further constant factor. The best known asymptotic upper bounds for $\tau_d$ come from Delsarte's linear programming bound~\cite{DelsarteGoethalsSeidel77}. Kabatiansky and Levenshtein~\cite{KabatianskyLevenshtein78} proved $\tau_d\le2^{(0.401+o(1))d}$, and the exponent was recently lowered to about $0.3966$ in~\cite[Chapter~2]{OpenAI26} and by Salmon~\cite[Theorem~1.1]{Salmon26}, who determined the exact exponent of the linear programming bound at the kissing angle. These upper bounds are still exponentially larger than \eqref{eq:CSW}. The base $2/\sqrt3$ in \eqref{eq:CSW} is exactly $3/\beta$. Hence \cref{thm:LowerBound} and \cref{prop:UpperBound} give
\begin{equation}\label{eq:Chain}
    \tau_d\ge3^df(\Bd)\ge\frac12\Bigl(\frac{2}{\sqrt3}\Bigr)^d.
\end{equation}
This recovers \eqref{eq:CSW} up to a factor of order $\sqrt d$. In the same way, a bound $f(\Bd)\ge\gamma^{-d+o(d)}$ with $\gamma<\beta$ would give $\tau_d\ge(3/\gamma)^{d+o(d)}$ and thus improve \eqref{eq:CSW} by an exponential factor. Finally, \cref{thm:LowerBound} and the left inequality in \eqref{eq:Chain} give the following, because $3^{-d}(2/\sqrt3)^d=\beta^{-d}$.

\begin{corollary}
    \label{cor:Kissing}
    If $\tau_d=(2/\sqrt3)^{d+o(d)}$, then $f(\Bd)=\beta^{-d+o(d)}$.
\end{corollary}

\Cref{prop:UpperBound} converts upper bounds for $\tau_d$ into upper bounds for $f(\Bd)$, but whether $f(\Bd)=\beta^{-d+o(d)}$ holds unconditionally remains open. With the best known upper bound for $\tau_d$, it gives only $f(\Bd)\le2.278^{-d}$ for large $d$, which is weaker than the upper bound in \eqref{eq:DDBounds}. Dall'Ara and Dumitrescu obtain this better bound by optimizing the radius $r$ instead of taking $r=2$.

\paragraph{Homothetic copies.}
By Dall'Ara's theorem~\cite[Theorem~2.2]{DallAra25} and \cref{thm:LowerBound}, we have $\beta^{-d+o(d)}\le F(\Bd)\le f(\Bd)$. For large $d$, this improves the bound $F(\Bd)\ge2.910^{-d}$ of~\cite[Theorem~1.2]{DallAraDumitrescu26Exp}. Together with \cref{cor:Kissing}, it also shows that if $\tau_d=(2/\sqrt3)^{d+o(d)}$, then $\frac1d\log F(\Bd)$ and $\frac1d\log f(\Bd)$ both converge to $-\log\beta$, which would answer question~(3) in \cite[Section~6]{DallAraDumitrescu26Survey}, namely to determine $\liminf_{d\to\infty}\frac1d\log f(\Bd)$.

\paragraph{Proof idea.}
For unit balls, Vitali's argument may select an arbitrary ball; since every discarded ball lies in the concentric ball of radius $3$, each step decreases the volume of the union by at most $3^d\abs{\Bd}$. Our proof is also greedy, but it selects balls for which this decrease is small. To find them, we assign each point of the union to the first ball that contains it, with respect to a fixed enumeration, and consider the set of pairs of points whose assigned balls intersect. The key observation is \cref{lem:Pairs}: if $p$ and $q$ are assigned to intersecting balls with centers $a$ and $b$, respectively, then $\norm{q-h_a(p)}\le\beta$ or $\norm{p-h_b(q)}\le\beta$, where $h_a$ denotes the homothety with center $a$ and ratio $-1/2$. For fixed $p$, the first alternative confines $q$ to a ball of radius $\beta$, and symmetrically for the second. Consequently, the set of these pairs has $2d$-dimensional measure at most $2\beta^d\abs{\Bd}$ times the volume of the union (\cref{lem:Conflicts}). Selecting a ball and discarding all balls that meet it removes from the union only points whose assigned ball meets the selected one, so averaging yields a ball whose selection decreases the volume of the union by at most $2\beta^d\abs{\Bd}$.

\Cref{lem:Pairs} follows from an identity for a $3\times3$ integer matrix with pairwise orthogonal rows of length~$3$. For $d\ge2$, its constant $\beta$ is attained, and $-1/2$ is the only optimal ratio (\cref{rem:Sharpness}). The lemma is the only step that uses the Euclidean structure; \cref{rem:ConvexBodies} records the bound that the argument gives for other centrally symmetric convex bodies. As in~\cite{XieGe26}, the argument uses the partition of the union induced by a fixed enumeration of the balls; unlike the proofs of \cite[Theorem~1.4]{XieGe26} and \cite[Theorem~1.1]{DallAraDumitrescu26Exp}, it does not use a maximum disjoint subfamily. The proof also yields a randomized algorithm that attains the bound in expectation, in expected polynomial time (\cref{rem:Algorithm}); Dall'Ara and Dumitrescu~\cite[Theorem~1.2]{DallAraDumitrescu26Exp} gave one for their bound.

\paragraph{Notation.}
We write $\norm{\cdot}$ for the Euclidean norm, $B(x,r)\coloneqq\set{y\in\R^d:\norm{y-x}\le r}$ for the closed ball with center $x$ and radius $r$, $\Bd\coloneqq B(0,1)$, and $\Sd\coloneqq\set{x\in\R^d:\norm{x}=1}$. Unit balls are closed, so that two unit balls $B(x,1)$ and $B(y,1)$ are disjoint if and only if $\norm{x-y}>2$. For a finite family $\calC$ of unit balls, $\bigcup\calC$ denotes its union and $\alpha(\calC)$ the largest number of pairwise disjoint balls in $\calC$. Thus $f(\Bd)$ is the infimum of $\alpha(\calC)\abs{\Bd}/\abs{\bigcup\calC}$ over all nonempty finite families $\calC$ of unit balls in $\R^d$. \Cref{thm:LowerBound} is proved in \cref{sec:LowerBound}, and \cref{prop:UpperBound} in \cref{sec:UpperBound}.

\section{The lower bound}
\label{sec:LowerBound}

We first prove the geometric inequality behind \cref{thm:LowerBound} (\cref{lem:Pairs}) and show that it is sharp (\cref{rem:Sharpness}). We then use it to find a ball whose selection removes little volume from the union (\cref{lem:Conflicts}) and deduce \cref{thm:LowerBound} by induction. Recall that $\beta=3\sqrt3/2$. For $a\in\R^d$, let
\begin{equation*}
    h_a(x)\coloneqq a-\tfrac12(x-a)=\tfrac12(3a-x),\qquad x\in\R^d,
\end{equation*}
be the homothety with center $a$ and ratio $-1/2$.

\begin{lemma}
    \label{lem:Pairs}
    Let $a,b,p,q\in\R^d$ with $\norm{p-a}\le1$, $\norm{q-b}\le1$ and $\norm{a-b}\le2$. Then
    \begin{equation*}
        \norm{q-h_a(p)}\le\beta\qquad\text{or}\qquad\norm{p-h_b(q)}\le\beta.
    \end{equation*}
\end{lemma}

\begin{proof}
    Put $u\coloneqq p-a$, $v\coloneqq q-b$ and $z\coloneqq b-a$. Then
    \begin{equation*}
        2\bigl(q-h_a(p)\bigr)=2z+u+2v\qquad\text{and}\qquad2\bigl(p-h_b(q)\bigr)=-2z+2u+v.
    \end{equation*}
    The coefficient vectors $(2,1,2)$ and $(-2,2,1)$ of these expressions with respect to $(z,u,v)$ are orthogonal and have length~$3$. We complete them to the matrix
    \begin{equation*}
        M\coloneqq\begin{pmatrix*}[r]2&1&2\\-2&2&1\\1&2&-2\end{pmatrix*},
    \end{equation*}
    whose rows are pairwise orthogonal and have length~$3$. Hence $M/3$ is an orthogonal matrix, so that $\norm{Mw}=3\norm{w}$ for all $w\in\R^3$. Applying this to the vectors $w=(z_k,u_k,v_k)$ formed by the $k$th coordinates of $z$, $u$ and $v$, and summing over $k=1,\dots,d$, we obtain
    \begin{equation}\label{eq:PairIdentity}
        \norm{2z+u+2v}^2+\norm{-2z+2u+v}^2+\norm{z+2u-2v}^2=9\bigl(\norm{z}^2+\norm{u}^2+\norm{v}^2\bigr).
    \end{equation}
    Dropping the third term on the left and using $\norm{z}\le2$ and $\norm{u},\norm{v}\le1$, we obtain $4\norm{q-h_a(p)}^2+4\norm{p-h_b(q)}^2\le9(4+1+1)=54$. Hence $\min\set{\norm{q-h_a(p)},\norm{p-h_b(q)}}\le\sqrt{27}/2=\beta$.
\end{proof}

\begin{remark}[Sharpness]
    \label{rem:Sharpness}
    For $t\in\R$, let $h_a^t(x)\coloneqq a-t(x-a)$ be the homothety with center $a$ and ratio $-t$, so that $h_a=h_a^{1/2}$. Let $d\ge2$, and let $e_1,e_2\in\R^d$ be orthonormal. The points $a=0$, $b=2e_1$, $p=-\frac12e_1+\frac{\sqrt3}2e_2$ and $q=\frac52e_1+\frac{\sqrt3}2e_2$ satisfy the assumptions of \cref{lem:Pairs}, and
    \begin{equation*}
        \norm{q-h_a^t(p)}^2=\norm{p-h_b^t(q)}^2=\tfrac14\bigl((5-t)^2+3(1+t)^2\bigr)=\beta^2+\bigl(t-\tfrac12\bigr)^2
    \end{equation*}
    for every $t\in\R$. Hence the constant $\beta$ in \cref{lem:Pairs} cannot be lowered, and $-\frac12$ is the only ratio for which the lemma holds with the constant~$\beta$.
\end{remark}

Now let $\calC=\set{B(x_1,1),\dots,B(x_n,1)}$ be a family of $n\ge1$ unit balls in $\R^d$ with union $U$. We assign each point of $U$ to the first ball that contains it, so that the set of points assigned to $B(x_i,1)$ is
\begin{equation*}
    A_i\coloneqq B(x_i,1)\setminus\bigcup_{j<i}B(x_j,1),\qquad i=1,\dots,n.
\end{equation*}
The sets $A_1,\dots,A_n$ are pairwise disjoint, some of them possibly empty, and their union is $U$; this decomposition is also used in~\cite{XieGe26}. The set of points of $U$ whose assigned ball meets $B(x_i,1)$ is
\begin{equation*}
    N_i\coloneqq\bigcup_{j\colon\norm{x_j-x_i}\le2}A_j,\qquad i=1,\dots,n.
\end{equation*}
When $B(x_i,1)$ and all balls meeting it are removed from $\calC$, only points of $N_i$ can leave the union.

\begin{lemma}
    \label{lem:Conflicts}
    Let $\calC$, $U$, $A_i$ and $N_i$ be as above. Then
    \begin{equation*}
        \sum_{i=1}^n\abs{A_i}\,\abs{N_i}\le2\beta^d\abs{\Bd}\,\abs{U}.
    \end{equation*}
    In particular, there is an index $i$ with $\abs{N_i}\le2\beta^d\abs{\Bd}$.
\end{lemma}

\begin{proof}
    Let $\abs{\cdot}$ also denote Lebesgue measure on $\R^d\times\R^d$, and consider the set $E\coloneqq\bigcup_{i=1}^nA_i\times N_i$ of pairs of points of $U$ whose assigned balls intersect. Since the sets $A_i\times N_i$ are pairwise disjoint, $\abs{E}=\sum_i\abs{A_i}\,\abs{N_i}$. Let
    \begin{equation*}
        E'\coloneqq\bigcup_{i=1}^n\set[\big]{(p,q)\in A_i\times\R^d:\norm{q-h_{x_i}(p)}\le\beta}
    \end{equation*}
    be the set of pairs for which the first alternative in \cref{lem:Pairs} holds. If $(p,q)\in E$, then $p\in A_i$ and $q\in A_j$ for some $i$ and $j$ with $\norm{x_i-x_j}\le2$, and \cref{lem:Pairs} with $a=x_i$ and $b=x_j$ shows that $(p,q)\in E'$ or $(q,p)\in E'$. Thus $E\subseteq E'\cup\sigma(E')$, where $\sigma(p,q)\coloneqq(q,p)$ preserves Lebesgue measure, and hence $\abs{E}\le2\abs{E'}$. By Fubini's theorem,
    \begin{equation*}
        \abs{E'}=\sum_{i=1}^n\int_{A_i}\abs[\big]{B\bigl(h_{x_i}(p),\beta\bigr)}\,dp=\beta^d\abs{\Bd}\,\abs{U},
    \end{equation*}
    which proves the first assertion. The second follows by averaging, since $\sum_i\abs{A_i}=\abs{U}>0$.
\end{proof}

\begin{proof}[Proof of \cref{thm:LowerBound}]
    Since the union of $m$ pairwise disjoint unit balls has volume $m\abs{\Bd}$, it suffices to show that every finite family $\calC$ of unit balls in $\R^d$ satisfies
    \begin{equation}\label{eq:Counting}
        \alpha(\calC)\ge\frac{\abs{\bigcup\calC}}{2\beta^d\abs{\Bd}}.
    \end{equation}
    We prove this by strong induction on the number $n$ of balls in $\calC$; for $n=0$ there is nothing to prove. Let $n\ge1$, write $\calC=\set{B(x_1,1),\dots,B(x_n,1)}$ and $U=\bigcup\calC$, and choose an index $i$ with $\abs{N_i}\le2\beta^d\abs{\Bd}$, which exists by \cref{lem:Conflicts}. Let $\calC_i$ be the family of balls in $\calC$ that are disjoint from $B(x_i,1)$. If $q\in U\setminus\bigcup\calC_i$, then $q\in A_j$ for some $j$, and the ball $B(x_j,1)$, which contains $q$, does not belong to $\calC_i$; hence it meets $B(x_i,1)$, so that $\norm{x_j-x_i}\le2$ and $q\in N_i$. Thus $U\setminus\bigcup\calC_i\subseteq N_i$, and therefore $\abs{\bigcup\calC_i}\ge\abs{U}-2\beta^d\abs{\Bd}$.

    The family $\calC_i$ does not contain $B(x_i,1)$ and therefore consists of fewer than $n$ balls. By the induction hypothesis, $\alpha(\calC_i)\ge\abs{\bigcup\calC_i}/(2\beta^d\abs{\Bd})\ge\abs{U}/(2\beta^d\abs{\Bd})-1$. Since $B(x_i,1)$ is disjoint from every ball in $\calC_i$, we obtain $\alpha(\calC)\ge\alpha(\calC_i)+1\ge\abs{U}/(2\beta^d\abs{\Bd})$.
\end{proof}

\begin{remark}[A randomized algorithm]
    \label{rem:Algorithm}
    Choosing $i$ as in \cref{lem:Conflicts} requires the volumes $\abs{N_i}$. The following randomized variant of the proof avoids computing them. Fix an enumeration of $\calC$. Choose a uniformly distributed point $P$ of the union of the current family, select the first ball that contains $P$, remove it and all balls that meet it from the current family, and repeat until no ball is left. The selected balls are pairwise disjoint, and their number $s(\calC)$ is, in expectation, at least the right-hand side of \eqref{eq:Counting}. To see this, we argue by induction as in the proof of \cref{thm:LowerBound}. In the notation of \cref{lem:Conflicts}, the first step selects $B(x_i,1)$ with probability $\abs{A_i}/\abs{U}$, and the algorithm then continues with the family $\calC_i$ of balls in $\calC$ that are disjoint from $B(x_i,1)$, for which $\abs{\bigcup\calC_i}\ge\abs{U}-\abs{N_i}$ as in that proof. Hence, by the induction hypothesis and the first assertion of \cref{lem:Conflicts},
    \begin{equation*}
        \E s(\calC)=1+\sum_{i=1}^n\frac{\abs{A_i}}{\abs{U}}\,\E s(\calC_i)\ge1+\sum_{i=1}^n\frac{\abs{A_i}}{\abs{U}}\cdot\frac{\abs{U}-\abs{N_i}}{2\beta^d\abs{\Bd}}\ge\frac{\abs{U}}{2\beta^d\abs{\Bd}}.
    \end{equation*}
    A uniformly distributed point of the union of the current family can be generated by rejection sampling: choose one of its balls uniformly at random and a uniformly distributed point $x$ in it, and accept $x$ with probability $1/k(x)$, where $k(x)$ is the number of its balls containing $x$; the expected number of trials is at most the number of balls in the current family. Hence the algorithm uses $O(n^3d)$ arithmetic operations and random samples in expectation.
\end{remark}

\begin{remark}[Centrally symmetric convex bodies]
    \label{rem:ConvexBodies}
    The Euclidean structure enters the proof of \cref{thm:LowerBound} only through \cref{lem:Pairs}. Let $K\subset\R^d$ be a centrally symmetric convex body. Since $f(K)$ does not change under translations of $K$, we may assume that $K=-K$. Let $\norm{\cdot}_K$ be the norm with unit ball $K$, so that $x+K$ and $y+K$ intersect if and only if $\norm{x-y}_K\le2$, and let $h_a^t$ be as in \cref{rem:Sharpness}. If $p\in a+K$, $q\in b+K$ and $\norm{a-b}_K\le2$, then $u\coloneqq p-a$, $v\coloneqq q-b$ and $z\coloneqq b-a$ satisfy $q-h_a^t(p)=z+v+tu$ and $p-h_b^t(q)=-z+u+tv$. Hence, for every $t\ge0$, \cref{lem:Pairs} holds for $\norm{\cdot}_K$ with $h_a^t$ in place of $h_a$ and with
    \begin{equation*}
        \beta_K(t)\coloneqq\max\set[\big]{\min\set{\norm{z+v+tu}_K,\norm{-z+u+tv}_K}:u,v\in K,\ z\in2K}
    \end{equation*}
    in place of $\beta$. Replacing $B(x,r)$ by $x+rK$ and $\norm{\cdot}$ by $\norm{\cdot}_K$ in the rest of the argument, we find that every finite family $\calC$ of translates of $K$ satisfies \eqref{eq:Counting} with $\beta_K(t)$ and $\abs{K}$ in place of $\beta$ and $\abs{\Bd}$. Since this holds for every $t\ge0$, we obtain $f(K)\ge\frac12\beta_K^{-d}$, where $\beta_K\coloneqq\inf_{t\ge0}\beta_K(t)$. For $K=\Bd$ with $d\ge2$, this is \cref{thm:LowerBound}, since $\beta_{\Bd}=\beta$ by \cref{lem:Pairs,rem:Sharpness}. The inequality $f(K)\ge\frac12\beta_K^{-d}$ is the analogue of the bound $f(K)\ge(2^d+\rho_2(K)^d)^{-1}$ of Dall'Ara and Dumitrescu~\cite[Theorem~2.2]{DallAraDumitrescu26Exp}, with $\rho_2(K)$ as in \cite[Definition~2.1]{DallAraDumitrescu26Exp}; for $d\ge2$, $\rho_2(\Bd)=\sqrt{5+2\sqrt3}\approx2.909$ \cite[Proposition~3.1]{DallAraDumitrescu26Exp}, which gives the bound $f(\Bd)\ge2.910^{-d}$ for large $d$ in \eqref{eq:DDBounds}.

    By the triangle inequality, $\beta_K\le3$ in general, and the vectors $u=v=e_1+e_2$ and $z=2e_1-2e_2$, where $e_1$ and $e_2$ are standard basis vectors, show that $\beta_K=3$ for the cube $K=[-1,1]^d$ with $d\ge2$.
\end{remark}

\section{The upper bound}
\label{sec:UpperBound}

\begin{proof}[Proof of \cref{prop:UpperBound}]
    Let $0<\delta<1$, and let $X$ be a finite subset of the sphere $2\Sd$ of radius $2$ such that every point of $2\Sd$ has distance at most $\delta$ from $X$; such a set exists by compactness. Let $\calC\coloneqq\set{\Bd}\cup\set{B(x,1):x\in X}$. Since $\norm{x}=2$ for $x\in X$, the ball $\Bd$ meets every other ball in $\calC$. Hence any two or more pairwise disjoint balls in $\calC$ have centers $x\in X$ at pairwise distances greater than $2$, and the points $x/2$ of $\Sd$ have pairwise distances greater than $1$. Thus $\alpha(\calC)\le\tau_d$.

    Let $p\in\R^d$ with $1+\delta<\norm{p}<3-\delta$, and put $y\coloneqq2p/\norm{p}\in2\Sd$. Then $\norm{p-y}=\abs[\big]{\norm{p}-2}<1-\delta$. By the choice of $X$, there is a point $x\in X$ with $\norm{x-y}\le\delta$, and it satisfies $\norm{p-x}<1$. Hence $\bigcup\calC$ contains $\Bd$ and the open annulus $\set{p\in\R^d:1+\delta<\norm{p}<3-\delta}$, and therefore
    \begin{equation*}
        f(\Bd)\le\frac{\alpha(\calC)\abs{\Bd}}{\abs{\bigcup\calC}}\le\frac{\tau_d}{1+(3-\delta)^d-(1+\delta)^d}.
    \end{equation*}
    Letting $\delta\to0$, we obtain $3^df(\Bd)\le\tau_d$.
\end{proof}

\section*{Acknowledgments}
The author used Anthropic's Claude to assist with literature research and manuscript preparation. The author retains full responsibility for the content of the manuscript, including all mathematical claims and references.

\bibliographystyle{alpha}
\bibliography{References}
\end{document}